\documentclass[11pt]{article}

\usepackage[english]{babel}
\usepackage[letterpaper,top=2cm,bottom=2cm,left=3cm,right=3cm,marginparwidth=1.75cm]{geometry}

\usepackage{amsmath}
\usepackage{amssymb}
\usepackage{amsthm}

\usepackage{graphicx}
\usepackage{booktabs}
\usepackage{caption}
\usepackage{subcaption}

\usepackage{xcolor}
\usepackage[utf8]{inputenc}
\usepackage{tikz}
\usetikzlibrary{calc,graphs,graphs.standard,quotes,decorations.pathreplacing,arrows.meta,positioning,decorations.markings}
\usepackage{enumerate}
\usepackage{float}

\usepackage[
    colorlinks=true,
    linkcolor=black,
    citecolor=black,
    urlcolor=black
]{hyperref}
\usepackage{doi}
\usepackage{textcomp}

\newtheorem{theorem}{Theorem}
\newtheorem{lemma}[theorem]{Lemma}
\newtheorem{corollary}[theorem]{Corollary}
\newtheorem{conjecture}[theorem]{Conjecture}

\newtheorem{proposition}[theorem]{Proposition}

\newtheorem{question}[theorem]{Question}

\title{\textbf{DOMINATION VERSUS PACKING IN $P_5$-FREE GRAPHS AND RELATED CLASSES}
\thanks{This manuscript was originally submitted to \textit{Discussiones Mathematicae Graph Theory} on September 22, 2026.}}

\author{%
Abias L.P. Vidal\textsuperscript{1,\textdagger}
\qquad
Christiane N. Campos\textsuperscript{2,\textdagger}\\
\qquad
Simone Dantas\textsuperscript{1,\textdagger}
\qquad
At\'ilio G.~Luiz\textsuperscript{3,\textdagger,*}
\\
\\
{\small
\textsuperscript{1} Fluminense Federal University, Campus Gragoat\'a, Niter\'oi, Rio de Janeiro, Brazil
}
\\
{\small
\textsuperscript{2} State University of Campinas, Campus Zeferino Vaz, Campinas, São Paulo, Brazil
}
\\
{\small
\textsuperscript{3}Federal University of Ceará, Campus Quixadá,
Quixadá, Ceará, Brazil
}
\\
{\small
\textsuperscript{\textdagger}These authors contributed equally to this work.
}
\\
{\small
\textsuperscript{*}Corresponding author.
}
\\
{\small
\textit{E-mails:}
abiasv@id.uff.br;
campos@ic.unicamp.br; 
sdantas@id.uff.br;
gomes.atilio@ufc.br
}
}

\date{\today}
\begin{document}

\maketitle

\begin{abstract}
In 2011, Henning, L\"{o}wenstein, and Rautenbach proved that $\gamma(G)\leq \Delta(G)\rho(G)$ for every graph $G$, where $\gamma(G)$, $\rho(G)$, and $\Delta(G)$ denote the domination number, the packing number, and the maximum degree of $G$, respectively.
More recently, G\'omez and Guti\'errez conjectured that every connected
graph $G$ with at least two vertices satisfies $\gamma(G)\leq (\Delta(G)-1)\rho(G)+1$.

Motivated by this conjecture, we study domination and packing in three forbidden-subgraph classes. We prove that every connected $P_5$-free graph
with $\Delta(G)>2$ satisfies $\gamma(G)\leq(\Delta(G)-1)\rho(G)$.

Thus, for this class, the bound holds for arbitrary maximum degree greater
than $2$ and strengthens the conjectured bound, giving an affirmative answer to a question posed by Henning, Maniya, and Pradhan. Moreover, we strengthen the result of Henning, Maniya, and Pradhan by proving that $\gamma(G)\leq 3$ for every connected subcubic $P_5$-free 
graph, and that $\gamma(G)\leq 2$ when $\rho(G)=1$.

We also show that every connected $(P_2\cup P_3)$-free or $(2K_2\cup K_1)$-free graph with maximum degree $4$ satisfies $\gamma(G)\leq3\rho(G)$, improving the conjectured bound for both classes. Finally, we show that the bound $\gamma(G)\leq3\rho(G)$ is sharp for each of the three classes when $\Delta(G)=4$.
\end{abstract}

\section{Introduction}

We consider finite, simple, and undirected graphs $G$ with vertex set $V(G)$ and edge set $E(G)$. 
A set $D \subseteq V(G)$ \textit{dominates} a vertex $v$ if $v$ is adjacent to some vertex in $D$ or $v\in D$. 
Similarly, $D$ is a \textit{dominating set} of $A \subseteq V(G)$ if, for every $v \in A$, $D$ dominates $v$. 
In particular, we say that $D$ is a dominating set of $G$ if $D$ is a dominating set of $V(G)$. 
The \textit{domination number} $\gamma(G)$ of $G$ is the minimum cardinality of a dominating set of $G$.
A set $S \subseteq V(G)$ is a \textit{packing} of $G$ if the closed neighborhoods of distinct vertices in $S$ are pairwise disjoint. 
A packing $S$ of $G$ is a \textit{maximal packing} if there is no vertex $v \in V(G) \setminus S$ such that $S' = S \cup \{v\}$ is a packing. 
Finally, the \textit{packing number} $\rho(G)$ of $G$ is the maximum cardinality of a packing in $G$. 
These two parameters are naturally related, and a central question is to determine sharp upper bounds
for the domination number in terms of the packing number.

\begin{figure}[!h]
\centering
\begin{subfigure}[b]{0.3\textwidth}
\centering
\begin{tikzpicture}

\node[draw, circle,inner sep=2pt] (A) at (1, 0) {};
\node[draw, circle,inner sep=2pt] (B) at (1.5, 0) {};
\node[draw, circle,inner sep=2pt] (C) at (2, 0) {};
\node[draw, circle,inner sep=2pt] (D) at (2.5,0) {};
\node[draw, circle,inner sep=2pt] (E) at (3, 0) {};

\draw[-] (A) -- (B);
\draw[-] (B) -- (C);
\draw[-] (C) -- (D);
\draw[-] (D) -- (E);

\end{tikzpicture}
\caption{$P_5$.}
\label{fig:7W1a}
\end{subfigure}
\begin{subfigure}[b]{0.3\textwidth}
\centering
\begin{tikzpicture}
\node[draw, circle,inner sep=2pt] (A) at (2.2, 0.5) {};
\node[draw, circle,inner sep=2pt] (B) at (2.7, 0.5) {};
\node[draw, circle,inner sep=2pt] (C) at (2, 0) {};
\node[draw, circle,inner sep=2pt] (D) at (2.5,0) {};
\node[draw, circle,inner sep=2pt] (E) at (3, 0) {};

\draw[-] (A) -- (B);

\draw[-] (C) -- (D);
\draw[-] (D) -- (E);
\end{tikzpicture}
\caption{$P_2\cup P_3$.}
\label{fig:7W1b}
\end{subfigure}
\begin{subfigure}[b]{0.3\textwidth}
\centering
\begin{tikzpicture}
\node[draw, circle,inner sep=2pt] (A) at (2.25, 0.5) {};
\node[draw, circle,inner sep=2pt] (B) at (1.5, 0) {};
\node[draw, circle,inner sep=2pt] (C) at (2, 0) {};
\node[draw, circle,inner sep=2pt] (D) at (2.5,0) {};
\node[draw, circle,inner sep=2pt] (E) at (3, 0) {};

\draw[-] (C) -- (B);

\draw[-] (D) -- (E);
\end{tikzpicture}
\caption{$2K_2\cup K_1$.}
\label{fig:7W1c}
\end{subfigure}
\caption{Forbidden subgraphs}
\label{fig:forbiden}
\end{figure}
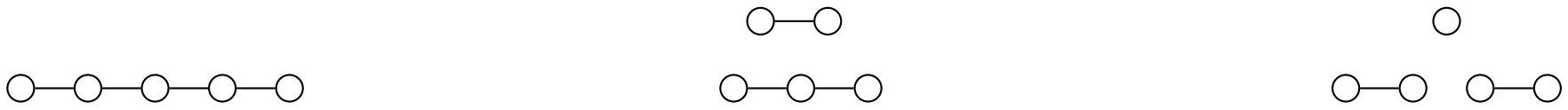

In 1975, Meir and Moon~\cite{meir1975} proved that
$\gamma(G)=\rho(G)$ for every tree $G$. Later, Haynes, Hedetniemi, and
Slater~\cite{Haynes1998} showed that $\rho(G)\leq\gamma(G)$ for every graph
$G$. In 2011, Henning, L\"{o}wenstein, and Rautenbach~\cite{henning2011}
proved the general upper bound
$\gamma(G)\leq\Delta(G)\rho(G)$. They also conjectured that every connected
subcubic graph satisfies $\gamma(G)\leq2\rho(G)$, apart from three
exceptional graphs, and verified this conjecture for claw-free graphs. A graph $G$ is an $H-$free graph, if $G$ contains no $H$ as an induced subgraph. The forbidden graphs mentioned in this paper are shown in Figure~\ref{fig:forbiden}.

Motivated by these results, G\'{o}mez and Guti\'{e}rrez~\cite{gomez2025} established upper bounds on the domination number 
for bipartite cubic graphs, maximal outerplanar graphs and biconvex graphs. Moreover, they proposed the following conjecture:
\begin{conjecture}[\cite{gomez2025}]\label{conjec:D-1}
If $G$ is a connected graph with at least two vertices, then $\gamma(G) \leq (\Delta(G)-1)\rho(G) +1$.
\end{conjecture}

Recently, Henning, Maniya, and Pradhan~\cite{henning2026} proved the
following result for connected $P_5$-free subcubic graphs.

\begin{theorem}[\cite{henning2026}]
\label{thm:henning}
If $G$ is a connected $P_5$-free graph with $\Delta(G)\leq 3$, then
$\gamma(G)\leq 2\rho(G)$.
\end{theorem}

They also established analogous bounds for connected
$(P_2\cup P_3)$-free and $(2K_2\cup K_1)$-free subcubic graphs, except
for a finite set of exceptional graphs. We refer to the forbidden graphs in Figure~\ref{fig:forbiden}.
They concluded by posing the following question.

\begin{question}[\cite{henning2026}]\label{que:henning2026}
If $G$ is a connected $P_5$-free graph, is it true that
$$\gamma(G)\leq (\Delta(G)-1)\rho(G)+1?$$
\end{question}

We note that $K_1$ is an exception to Question~\ref{que:henning2026} as stated.  For connected $P_5$-free graphs with at least two vertices, however, the answer  is affirmative. Indeed, if $\Delta(G)\leq 2$, then $G$ is a path or a cycle, and since $G$ is $P_5$-free, it is easy to check that the desired inequality follows directly. Therefore, it remains to consider the case $\Delta(G)>2$. For this case, in this work, we prove the stronger bound $\gamma(G)\leq (\Delta(G)-1)\rho(G)$.

Moreover, in the connected subcubic $P_5$-free case, we strengthen the result of
Henning, Maniya, and Pradhan~\cite{henning2026} by proving that
$\gamma(G)\leq 3$ for every such graph, with the stronger bound
$\gamma(G)\leq 2$ when $\rho(G)=1$.

For connected $(P_2\cup P_3)$-free or $(2K_2\cup K_1)$-free graphs with
maximum degree $4$, we prove that
$$\gamma(G)\leq 3\rho(G)=(\Delta(G)-1)\rho(G),$$
which also strengthens the bound proposed in Conjecture~\ref{conjec:D-1}
for these two classes.

This paper is organized as follows. In Section~\ref{sec:pre}, we introduce
notation and auxiliary results used throughout the paper. In
Section~\ref{sec:main}, we study connected $P_5$-free graphs and prove our
general bound for arbitrary maximum degree greater than $2$, together with
the strengthened bound for the subcubic case. In Section~\ref{sec:both}, we
consider connected $(P_2\cup P_3)$-free and $(2K_2\cup K_1)$-free graphs with
maximum degree $4$ and establish the corresponding bound
$\gamma(G)\leq 3\rho(G)$. Finally, in Section~\ref{sec:concl}, we summarize
our results and show that the bound $\gamma(G)\leq 3\rho(G)$ is sharp for all
three classes when $\Delta(G)=4$.

\section{Preliminaries}\label{sec:pre}

In this section, we present definitions and results that are used throughout the paper.
The \textit{degree} of a vertex $v$ in a graph $G$, denoted by $d_G(v)$, is the number of edges that are incident to $v$ in $G$.
The \textit{open neighborhood} $N_G(v)$ of a vertex $v \in V(G)$ is the set of all vertices in $V(G)$ that are adjacent to $v$. 
The \textit{closed neighborhood} of $v$ is the set $N_G[v] = N_G(v) \cup \{v\}$. 
For a set $A \subseteq V(G)$, we denote $N_G(A) = \bigcup_{v \in A} N_G(v)$ and $N_G[A] = \bigcup_{v \in A} N_G[v]$. 
The subgraph of $G$ \textit{induced} by a set $A \subseteq V(G)$, denoted by $G[A]$, 
is the graph with vertex set $A$ and edge set consisting of all edges of $G$ with both endpoints in $A$.
A \textit{path} $P_n$ in a graph $G$ is a sequence of distinct vertices $v_1 v_2 \cdots v_n$ such that 
$v_{i}v_{i+1} \in E(G)$ for each $i \in \{1, \ldots, n-1\}$.
The \textit{length} of $P_n$ is the number $n-1$ of its edges.
The \textit{distance} $d_G(u,v)$ between two vertices $u$ and $v$ in $G$ is the length of a shortest path between them in $G$. 

Let $S$ be a fixed maximum packing of a graph $G$. Throughout the paper, for a vertex $v\in S$, let $W\subseteq (V(G)\setminus N_G[S])$ be a set of vertices at distance two from $v$.
Define $U=N_G(v)$ and $X=\{v\} \cup U\cup W$. 

Next, we present some auxiliary results about the sets $S$, $U$ and $W$.

\begin{proposition}\label{prop:U}
Let $G$ be a graph with $\Delta(G)=4$ 
and $v\in S$ be a vertex with $d(v) = 4$.
Let $u\in U$ be such that $N_G(u)\cap U\neq\emptyset$.
If there is no set $D\subseteq X$ such that $D$ dominates $X$ and $|D|\leq 3$, 
then there exists a vertex $w\in W$ such that $N_G(w)\cap U=\{u\}$.
\end{proposition}
\begin{proof}
Let $D=U\setminus\{u\}$, so $|D|=3$. Since $v$ is adjacent to every vertex of $U$ and $N_G(u)\cap U\neq\emptyset$, $D$ dominates $\{v\}\cup U$. Moreover every $w\in W$ has a neighbor in $U$, so $D$ dominates $X$ unless some $w\in W$ satisfies $N_G(w)\cap U=\{u\}$.
\end{proof}

\begin{proposition}\label{prop:2D}
Let $G$ be a graph with $\Delta(G)=4$ 
and $v\in S$ be a vertex with $d(v) = 4$.
If, for every pair of vertices $w,\ w' \in W$, there is a vertex $u \in U$ such that $w$ and $w'$ are both adjacent to $u$, then there is a set $D \subset U$ such that $|D| = 2$ and $D$ dominates $W$.
\end{proposition}
\begin{proof}
For each $w\in W$, let $A_w=N_G(w)\cap U$. We have to find two vertices of $U$ such that every vertex of $W$ is adjacent to at least one of them, i.e., to find $D\subset U$ with $|D|=2$ such that $D\cap A_w\neq\emptyset$ for every $w\in W$.

The result follows immediately if $W=\emptyset$. If $W\not=\emptyset$, choose $w_0\in W$ such that $|A_{w_0}|$ is minimum. 
By hypothesis, $A_w\cap A_{w'}\neq\emptyset$ for every $w,w'\in W$.

Suppose that$|A_{w_0}|\leq 2$. By hypothesis, $A_{w_0}\cap A_w\neq\emptyset$ for every $w\in W$. If $|A_{w_0}|=2$, let $D=A_{w_0}$. If $|A_{w_0}|=1$, then the unique vertex of $A_{w_0}$ belongs to $A_w$ for every $w\in W$. Hence, by adding any other vertex of $U$, we obtain $D\subset U$ with $|D|=2$ such that $D\cap A_w\neq\emptyset$ for every $w\in W$, and $D$ dominates $W$.

Now suppose that $|A_{w_0}|\geq 3$. By the choice of $w_0$ we have $|A_w|\geq 3$ for every $w\in W$. Let $D\subset U$ with $|D|=2$. If there exists a vertex $w\in W$ that is not dominated by $D$, then $D\cap A_w=\emptyset$, and so $A_w\subseteq U\setminus D$. Since $|U|=4$ and $|D|=2$, we have $|U\setminus D|=2$, which implies $|A_w|\leq 2$, a contradiction. Thus, $D$ dominates $W$.
\end{proof}

\section{Domination and packing in $P_5$-free graphs}\label{sec:main}
 
In this section, we establish our main result for connected $P_5$-free graphs.
More precisely, we prove that every connected $P_5$-free graph with arbitrary
maximum degree $\Delta(G)>2$ satisfies
$$\gamma(G)\leq (\Delta(G)-1)\rho(G).$$
In particular, it extends the result of Henning, Maniya, and
Pradhan~\cite{henning2026} for connected subcubic $P_5$-free graphs and gives an
affirmative answer to Question~\ref{que:henning2026} concerning the
conjecture of G\'omez and Guti\'errez. Moreover, we
strengthen the result of Henning, Maniya, and Pradhan by proving that
$\gamma(G)\leq 3$ for every connected subcubic $P_5$-free graph, with the stronger
bound $\gamma(G)\leq 2$ when $\rho(G)=1$.

In order to prove the result, we use the following theorem. 

\begin{theorem}[\cite{BacsoTuza1990}]
\label{thm:BacsoTuza}
Every $P_5$-free connected graph has a dominating set that induces either a clique or a $P_3$.
\end{theorem}

Now we are ready to establish our main result: 

\begin{theorem}
If $G$ is a connected $P_5$-free graph with $\Delta(G) > 2$, then $\gamma(G) \leq (\Delta(G)-1) \rho(G)$.
\end{theorem}
\begin{proof}
Suppose, by contradiction, that there is a $P_5$-free connected graph $G$ such that $\gamma (G) > (\Delta(G)-1)\rho(G)$.
  
If $\Delta(G)=3$, then Theorem~\ref{thm:henning} implies
$\gamma(G)\leq 2\rho(G)=(\Delta(G)-1)\rho(G)$, a contradiction.
Therefore, $\Delta(G)\geq 4$.

By Theorem~\ref{thm:BacsoTuza}, every connected
$P_5$-free graph has a dominating set that induces either a clique or a $P_3$.

If $G$ has a dominating $P_3$, then $\gamma(G)\leq 3$. Since
$\Delta(G)\geq 4$ and $\rho(G)\geq 1$, we have
$$\gamma(G)\leq 3\leq \Delta(G)-1\leq (\Delta(G)-1)\rho(G),$$
contradicting our assumption. Hence, $G$ has a dominating clique.

Let $K\subseteq V(G)$ be a dominating clique of minimum cardinality.
Since $K$ is a clique, we have $|K|\leq \Delta(G)+1.$

If $|K|=\Delta(G)+1$, every vertex of $K$ already has
$\Delta(G)$ neighbors in $K$. Hence, no vertex of $K$ has a neighbor in
$V(G)\setminus K$. Since $G$ is connected, it follows that $V(G)=K$.
Therefore, $G$ is complete and $\gamma(G)=1$, contradicting our assumption,
since $\Delta(G)\geq 4$.
Hence, $|K|\leq \Delta(G)$.

For $|K|\leq \Delta(G)-1$, we obtain
$$
\gamma(G)\leq |K|\leq \Delta(G)-1
\leq (\Delta(G)-1)\rho(G),
$$
contradicting our assumption. Hence, $|K|=\Delta(G)$.

Since $K$ is a dominating set and $|K|=\Delta(G)$, we have
$\gamma(G)\leq\Delta(G)$. Hence,
$\Delta(G)\geq\gamma(G)>(\Delta(G)-1)\rho(G),$
and consequently
$$
\rho(G)<\frac{\Delta(G)}{\Delta(G)-1}.
$$
Since $\Delta(G)\geq4$, we have
$$
\frac{\Delta(G)}{\Delta(G)-1}\leq \frac{4}{3}<2.
$$
As $\rho(G)$ is a positive integer, it follows that $\rho(G)=1$.
Therefore,
$\Delta(G)-1<\gamma(G)\leq\Delta(G),$
and hence
$\gamma(G)=\Delta(G).$

Since $\rho(G)=1$, we have $diam(G)\leq2$. Thus, for every
$v\in V(G)$, the set $N_G(v)$ is a dominating set of $G$. Therefore,
$\Delta(G)=\gamma(G)\leq d_G(v)\leq\Delta(G).$
Hence, $d_G(v)=\Delta(G)$ for every $v\in V(G)$, and consequently $G$ is
regular.

Let $A=V(G)\setminus K$. Since $G$ is regular and $|K|=\Delta(G)$,
every vertex $v\in K$ has $\Delta(G)-1$ neighbors in $K$ and therefore
exactly one neighbor in $A$.
We claim that every vertex of $A$ has exactly one neighbor in $K$.
Since $K$ is a dominating set, every vertex of $A$ has at least one
neighbor in $K$. If some $x\in A$ has two neighbors $v_1,v_2\in K$,
then $K\setminus\{v_1\}$ is still a dominating clique. Indeed, the only
neighbor of $v_1$ in $A$ is $x$, which is also adjacent to $v_2$.
This contradicts the choice of $K$ as a dominating clique of minimum
cardinality. Hence, $|N_G(x)\cap K|=1$ for every $x\in A$.
Since every vertex of $K$ also has exactly one neighbor in $A$, the edges 
between $A$ and $K$ form a perfect matching. Therefore,
$|A|=|K|=\Delta(G).$

For every $x\in A$, since $G$ is regular and $|N_G(x)\cap K|=1$, we have
$|N_G(x)\cap A|=\Delta(G)-1.$
Since $|A|=\Delta(G)$, it follows that $A$ is a clique.

Choose an edge $x_1v_1$ with $x_1\in A$ and $v_1\in K$. Since both $A$
and $K$ are cliques, the set $\{x_1,v_1\}$ is a dominating clique of $G$:
the vertex $x_1$ dominates $A$, while $v_1$ dominates $K$. However,
$|\{x_1,v_1\}|=2<\Delta(G)=|K|$,
contradicting the choice of $K$ as a dominating clique of minimum
cardinality.
\end{proof}

\begin{corollary}
If $G$ is a connected $P_5$-free graph with $\Delta(G)\leq3$, then
$\gamma(G)\leq 3$. Moreover, if $\rho(G)=1$, then $\gamma(G)\leq2$.
\end{corollary}
\begin{proof}

By Theorem~\ref{thm:henning}, 
$\gamma(G)\leq 2\rho(G)$. Hence, if $\rho(G)=1$, then $\gamma(G)\leq 2$.
Now suppose that $\rho(G)\geq 2$. By Theorem~\ref{thm:BacsoTuza}, $G$ has a dominating clique or a dominating
$P_3$. In the latter case, $\gamma(G)\leq 3$. If $G$ has a dominating
clique $K$, then $|K|\leq 4$. If $|K|\leq 3$, we again have
$\gamma(G)\leq 3$. If $|K|=4$, then every vertex of $K$ already has
degree $3$ in $K$. Since $G$ is connected, it follows that $G=K_4$,
and hence $\gamma(G)=1$. Therefore, $\gamma(G)\leq 3$.
\end{proof}

\section{The $(P_2\cup P_3)$-free and $(2K_2\cup K_1)$-free graph classes}\label{sec:both}

In this section, we study connected $(P_2\cup P_3)$-free and $(2K_2\cup K_1)$-free graphs with maximum degree $4$, and prove that in both classes $\gamma(G)\leq 3\rho(G)$. We first consider the case $\rho(G)=1$. In this case, a common lemma is used to show that $\gamma(G)\leq 3$ for graphs belonging to either of the two forbidden-subgraph classes. We then assume that $\rho(G)\geq 2$ and treat the $(P_2\cup P_3)$-free and $(2K_2\cup K_1)$-free cases separately. Finally, we summarize these results in Theorem~\ref{thm:main-forbidden}, which gives the main result of this section.

In the case $\rho(G)=1$, we use the classical Moore bound to restrict the
possible values of the order of $G$.

\begin{theorem}[Moore bound~\cite{HoffmanSingleton1960}]
\label{thm:MooreBound}
If $G$ is a connected graph with maximum degree $\Delta(G)\geq 2$ and
$\operatorname{diam}(G)\leq 2$, then
$$
|V(G)|\leq 1+\Delta(G)+\Delta(G)(\Delta(G)-1).
$$
A graph attaining equality in this bound is called a Moore graph.
\end{theorem}

We now use this bound to prove the common lemma for the case $\rho(G)=1$.

\begin{lemma}\label{lem:rho1}
Let $G$ be a connected $(P_2 \cup P_3)$-free or $(2K_2\cup K_1)$-free graph with $\Delta(G)=4$. 
If $\rho(G)=1$, then $\gamma(G)\leq 3$.
\end{lemma}
\begin{proof}
Let $n=|V(G)|$. Since $\rho(G)=1$, no two vertices of $G$ are at distance at least $3$. 
Hence, $diam(G)\leq 2$.  

Suppose that $\gamma(G)\geq 4$. 
First, we claim that $G$ must be $4$-regular. 
Indeed, let $v\in V(G)$. Since $diam(G)\leq 2$, the set $N_G(v)$ dominates $G$. 
Every vertex outside $N_G[v]$ is at distance $2$ from $v$ and therefore has a neighbor in $N_G(v)$. 
Consequently, $4\leq \gamma(G)\leq |N_G(v)|=d_G(v)\leq 4$. Hence, $d_G(v)=4$ for every $v\in V(G)$, and therefore $G$ is $4$-regular.
Since $G$ has maximum degree $4$ and diameter at most $2$, by
Theorem~\ref{thm:MooreBound},
$n\leq 1+4+4(4-1)=17.$

We next show that $n\geq 11$. 
Since $\gamma(G)\geq 4$, no set of three vertices dominates $G$. Hence, for every set $D\subseteq V(G)$ with $|D|=3$, there exists a vertex $x\in V(G)$ that is not dominated by $D$. Similarly, $D\cap N_G[x]=\emptyset$, and therefore
$D\subseteq V(G)\setminus N_G[x]$.

Since $G$ is $4$-regular, we have $|N_G[x]|=5$ for every $x\in V(G)$. Thus, for a fixed vertex $x$, there are exactly
$\binom{n-5}{3}$ sets of three vertices that do not dominate $x$. 
Moreover, since no set of three vertices dominates $G$, each of the $\binom{n}{3}$ sets of three vertices fails 
to dominate at least one vertex of $G$. Therefore,
$ \binom{n}{3} \leq n\binom{n-5}{3}$, and this inequality does not hold for $5\leq n\leq 10$. Hence, $11\leq n\leq 17$.

If $n=17$, then equality holds in the Moore bound and, by
Theorem~\ref{thm:MooreBound}, $G$ is a Moore graph.
Hoffman and Singleton~\cite{HoffmanSingleton1960} proved that, for a Moore graph of diameter $2$, the possible values of $\Delta(G)$ are $2$, $3$, $7$, and possibly $57$. Therefore, no Moore graph with $\Delta(G)=4$ and diameter $2$ exists and hence $n\neq 17$.

Furthermore, Erd\H{o}s, Fajtlowicz and Hoffman~\cite{ErdosFH1980} proved that, except for $C_4$, there is no graph of diameter $2$, maximum degree $\Delta$, and  $n=\Delta^2$. Thus, for $\Delta(G)=4$, the case $n=16=4^2=\Delta(G)^2$ is impossible. 

If $n\in\{14,15\}$ then, up to isomorphism, there is a unique $4$-regular graph of order $n$ and diameter $2$ for each of these two orders~\cite{BJ1988,Coolsaet2023,MillerSiran2013}, depicted in Figures~\ref{fig:graph14} and~\ref{fig:graph15}, respectively. 
Both graphs have $(P_2\cup P_3)$ and $(2K_2\cup K_1)$, as indicated by the highlighted edges in each figure. 
Therefore, $n\neq 14$ and $n\neq 15$.
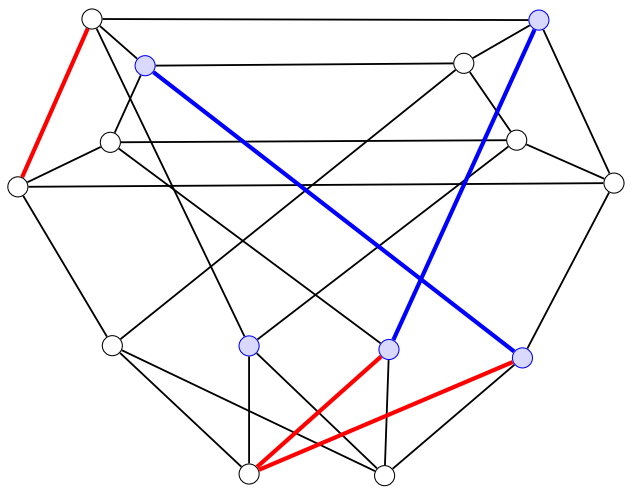
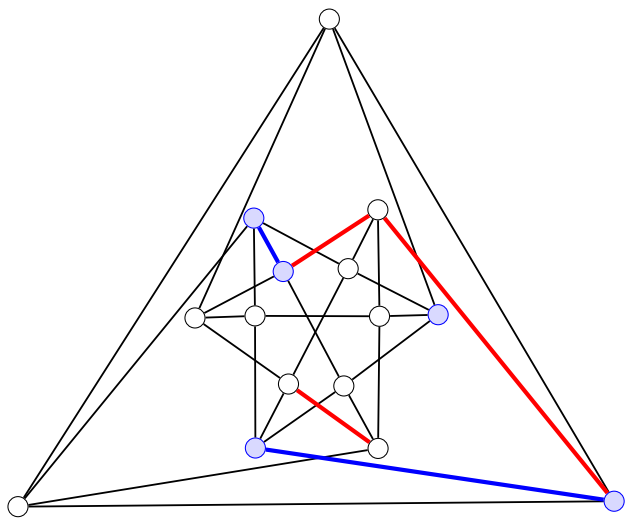
\begin{figure}[!h]
\centering
\begin{subfigure}[b]{0.30\textwidth}
\centering
\resizebox{0.90\linewidth}{!}{
\begin{tikzpicture}[main_node/.style={circle,draw,minimum size=0.7em,inner sep=1.5pt}]

\node[main_node] (0) at (-1.754111180671158, -1.2491303357140016) {};
\node[main_node, draw=blue, fill=blue!15] (1) at (1.9142871646190704, 0.3092717679998995) {};
\node[main_node, draw=blue, fill=blue!15] (2) at (0.12291762287906849, 0.4217336242132248) {};
\node[main_node] (3) at (-3.589480043957506, 0.47308626629216377) {};
\node[main_node, draw=blue, fill=blue!15] (4) at (-1.754483517576382, 0.46995367726483295) {};
\node[main_node, draw=blue, fill=blue!15] (5) at (-3.1495097892592945, 4.230472155510835) {};
\node[main_node] (6) at (3.1428571428571423, 2.6551830271014323) {};
\node[main_node] (7) at (-3.616131041631141, 3.2023200502074176) {};
\node[main_node] (8) at (-4.857142857142858, 2.6046266699067093) {};
\node[main_node] (9) at (1.8371883823547952, 3.2312172331826474) {};
\node[main_node, draw=blue, fill=blue!15] (10) at (2.135042795652149, 4.84249477110316) {};
\node[main_node] (11) at (1.1272491937100915, 4.262354493444388) {};
\node[main_node] (12) at (-3.8626913564825416, 4.857142857142858) {};
\node[main_node] (13) at (0.06427610924920124, -1.2711322373366354) {};

\path[draw, line width=0.7pt]
(0) edge (3)
(0) edge (4)
(1) edge (6)
(1) edge (13)
(2) edge (7)
(2) edge (13)
(3) edge (8)
(3) edge (11)
(3) edge (13)
(4) edge (9)
(4) edge (12)
(4) edge (13)
(5) edge (7)
(5) edge (11)
(5) edge (12)
(6) edge (8)
(6) edge (9)
(6) edge (10)
(7) edge (8)
(7) edge (9)
(8) edge (12)
(9) edge (11)
(10) edge (11)
(10) edge (12);

\path[draw, red, line width=1.6pt]
(1) edge (0)
(0) edge (2)
(8) edge (12);

\path[draw, blue, line width=1.6pt]
(1) edge (5)
(2) edge (10);

\end{tikzpicture}
}
\caption{$n=14$.}
\label{fig:graph14}
\end{subfigure}
\hspace{0.04\textwidth}
\begin{subfigure}[b]{0.30\textwidth}
\centering
\resizebox{0.90\linewidth}{!}{
\begin{tikzpicture}[main_node/.style={circle,draw,minimum size=0.7em,inner sep=1.5pt}]

\node[main_node] (0) at (-0.02768851029169994, 2.297861133149077) {};
\node[main_node, draw=blue, fill=blue!15] (1) at (3.1428571428571423, -1.6130012554694764) {};
\node[main_node, draw=blue, fill=blue!15] (2) at (-1.2978023113643102, 1.4700629434154864) {};
\node[main_node] (3) at (-0.005661511652307993, 0.8690491796348265) {};
\node[main_node] (4) at (-0.4264243911661918, 1.5079435244467811) {};
\node[main_node] (5) at (-1.2271835583292388, -0.04022499342189789) {};
\node[main_node, draw=blue, fill=blue!15] (6) at (-1.6712961748199826, -0.898676809740163) {};
\node[main_node] (7) at (-2.481980143280607, 0.846528692462698) {};
\node[main_node] (8) at (-0.025014251898597628, -0.9043405981210428) {};
\node[main_node] (9) at (-0.48450675920149244, -0.06603013466615337) {};
\node[main_node] (10) at (-1.6764078179253408, 0.8743721365604817) {};
\node[main_node] (11) at (-0.6788504949425125, 4.857142857142858) {};
\node[main_node] (12) at (-4.857142857142858, -1.6858628492351535) {};
\node[main_node, draw=blue, fill=blue!15] (13) at (-1.6925531088483687, 2.18641271644573) {};
\node[main_node, draw=blue, fill=blue!15] (14) at (0.7812050663848238, 0.890177328134679) {};

\path[draw, line width=0.7pt]
(0) edge (3)
(0) edge (4)
(1) edge (11)
(1) edge (12)
(2) edge (7)
(2) edge (9)
(3) edge (8)
(3) edge (10)
(3) edge (14)
(4) edge (5)
(4) edge (13)
(4) edge (14)
(5) edge (6)
(5) edge (7)
(6) edge (9)
(6) edge (10)
(7) edge (10)
(7) edge (11)
(8) edge (9)
(8) edge (12)
(9) edge (14)
(10) edge (13)
(11) edge (12)
(11) edge (14)
(12) edge (13);

\path[draw, red, line width=1.6pt]
(1) edge (0)
(0) edge (2)
(5) edge (8);

\path[draw, blue, line width=1.6pt]
(1) edge (6)
(2) edge (13);

\end{tikzpicture}
}
\caption{$n=15$.}
\label{fig:graph15}
\end{subfigure}

\caption{The unique $4$-regular graphs of diameter $2$ and orders $14$ and $15$, respectively. The highlighted red edges induce a $P_2\cup P_3$; and the highlighted blue edges together with the blue vertex induce a $2K_2\cup K_1$.}
\label{fig:graphs1415}
\end{figure}

According to the House of Graphs Database~\cite{Coolsaet2023}, there are 1544 pairwise nonisomorphic diameter-two 4-regular graphs of order 12 and 10778 pairwise nonisomorphic diameter-two 4-regular graphs of order 13. 
Using the Julia programming language, we developed an algorithm~\footnote{The code and experimental results are available in the GitHub repository: \url{https://github.com/Atilio-Luiz/experiment_domination_packing.git}.} to compute the diameter of a connected graph by performing a breadth-first search from each vertex. Using this algorithm, we verified that there are 26 pairwise nonisomorphic diameter-two 4-regular graphs of order 12 and 10 such graphs of order 13, thus confirming the result given by the OEIS sequence~\cite{OEIS_A296620}. 

Through an exhaustive search, we verified that all these 36 diameter-two 4-regular graphs contain an induced $2K_2\cup K_1$, whereas only one of them is $(P_2\cup P_3)$-free. For this unique graph, we found a dominating set of size 3.

If $n=11$, then, since $G$ is $4$-regular, Clark and Dunning~\cite{ClarkDunning1997} proved that every graph of order at most $16$ with minimum degree at least $4$ satisfies $\gamma(G)\leq n/3$. 
Hence, $\gamma(G)\leq \frac{11}{3}$ and, since $\gamma(G)$ is an integer, $\gamma(G)\leq 3$, contradicting our assumption that $\gamma(G)\geq 4$. Therefore, $n\neq 11$. This completes the proof.
\end{proof}

\subsection*{$(P_2 \cup P_3)$-free and $\rho(G) \geq 2$}

\begin{lemma}\label{lem:rho2_P2cupP3_Uindep}
Let $G$ be a connected $(P_2\cup P_3)$-free graph with $\Delta(G)=4$.
Among all maximum packings of $G$, let $S$ be one for which $|S_1|$ is
maximum, where $S_1=\{s\in S:d_G(s)=1\}$. Let $v\in S$ and suppose that
$|S|\geq2$. If $U$ is an independent set, then there exists a set
$D\subseteq V(G)$ that dominates $X=\{v\}\cup U\cup W$ and satisfies
$|D|\leq3$.
\end{lemma}
\begin{proof}
If $d_G(v)\leq 3$, then $D=N_G(v)$ dominates $X$, since every vertex of
$W$ has a neighbor in $U=N_G(v)$. Hence, $|D|\leq 3$. So,
assume that $d_G(v)=4$, and thus $U=N_G(v)=\{u_1,u_2,u_3,u_4\}$.
Suppose, to the contrary, that there is no set $D\subseteq X$ with
$|D|\leq 3$ that dominates $X$.

Let $\mathcal U=\{u\in U:N_G(u)\cap W\neq\emptyset\}$. If $|\mathcal U|\leq 2$, then $D=\{v\}\cup\mathcal U$ dominates $X$ and $|D|\leq 3$. 
Thus, at least three vertices of $U$ have neighbors in $W$.

Since $|S|\geq 2$, there is a vertex $v'\in S$ such that $v'\neq v$. Moreover, since $G$ is connected,  the vertex $v'$ is adjacent to a
vertex $u'$. Note that, since $v$ and $v'$ are in $S$, for every $u\in U$, the edges $vu'$ and $v'u$ are not in $E(G)$. Therefore, if there is a pair
of vertices $u_i,u_j\in U$ such that $\{u_i,u_j\}\cap N_G(u')=\emptyset$, then $G[\{v',u',u_i,v,u_j\}]\cong P_2\cup P_3$, a contradiction. Thus, for every pair of vertices $u_i,u_j\in U$, the vertex $u'$ is adjacent to at least one of them, implying that $|N_G(u')\cap U|\geq 3$; in fact, by the
maximum degree of $G$, we have $|N_G(u')\cap U|=3$. Without loss of generality, we assume that $\{u_1,u_2,u_3\}\subseteq N_G(u')$.

Suppose that there is a vertex $x\in N_G(u_4)\setminus\{v\}$. By the hypothesis that $U$ is independent, $x\notin U$, and since $N_G(u')=\{v',u_1,u_2,u_3\}$, the vertex $x$ is not in $N_G(u')$. Therefore, if $x\notin N_G(v')$, then $G[\{v',u',x,u_4,v\}]\cong P_2\cup P_3$, a contradiction. Thus, for every vertex $x\in N_G(u_4)\setminus\{v\}$, the vertex $x$ is adjacent to $v'$, and by the definition of $W$, the vertex $x$ is not in $W$.
Thus, since at least three vertices in $U$ have neighbors in $W$, the vertices $u_1,u_2$, and $u_3$ have neighbors in $W$. Therefore, for
$i\in\{1,2,3\}$, there exists a vertex $w_i\in W$ such that $w_iu_i\in E(G)$.

We know that $x$ is adjacent to $v'$ and $u_4$. If $x$ had two vertices of $U$ that were not its neighbors, say, $u_i$ and $u_j$, then $G[v',x,u_i,v,u_j] \cong P_2\cup P_3$. 
Therefore, $x$ is nonadjacent to at most one vertex of $U$.
Hence, $|N(x)\cap U|\geq 3$. Since $u_4\in N(x)\cap U$, there are at least two other vertices in $U$ adjacent to $x$. Since $d_G(x) \le 4$ and $x$ already has the neighbor $v'$, we have that $N(x)=\{v',u_i,u_j,u_4\}$ for two $i,j \in \{1,2,3\}$. Without loss of generality, assume that $N_G(x)=\{v',u_2,u_3,u_4\}$. Hence, $G[\{w_1,u_1,u_4,x,v'\}]\cong P_2\cup P_3$, a contradiction. Therefore, $N_G(u_4)=\{v\}$.
  
However, since $N_G(u_4)=\{v\}$, for every $s\in S\setminus\{v\}$ we have $d_G(u_4,s)\geq 4$. Therefore, the set $S'=(S\setminus\{v\})\cup\{u_4\}$ is a maximum packing with $|S'|=|S|$. Moreover, since $d_G(v)=4$ and $d_G(u_4)=1$, we have $|S'_1|>|S_1|$, contradicting the choice of $S$.
\end{proof}

\begin{lemma}\label{lem:rho2_P2cupP3_Unotindep}
Let $G$ be a connected $(P_2\cup P_3)$-free graph with $\Delta(G)=4$.
Among all maximum packings of $G$, let $S$ be one for which $|S_1|$ is
maximum, where $S_1=\{s\in S:d_G(s)=1\}$. Let $v\in S$ and suppose that
$|S|\geq2$. If $U$ is not an independent set, then there exists a set
$D\subseteq V(G)$ that dominates $X=\{v\}\cup U\cup W$ and satisfies
$|D|\leq3$.
\end{lemma}
\begin{proof}
If $d_G(v)\leq 3$, then $D=N_G(v)$ dominates $X$ and $|D|\leq 3$. Therefore, assume that $d_G(v)=4$, and thus $U=N_G(v)=\{u_1,u_2,u_3,u_4\}$. For the purpose of contradiction, suppose that there is no set $D\subseteq X$ with $|D|\leq 3$ that dominates $X$.
Since $U$ is not independent, there are at least two vertices $u_i,u_j\in U$ such that $u_iu_j\in E(G)$. Without loss of generality, assume that $u_1$ and $u_2$ are adjacent. 

By Proposition~\ref{prop:U}, for $i\in\{1,2\}$, there is a vertex $w_i\in W$ such that $N_G(w_i)\cap U=\{u_i\}$. Furthermore, if $W\subseteq N_G(\{u_1,u_2\})$, then $D=\{u_1,u_2,v\}$ dominates $X$ and $|D|=3$, a contradiction. Thus, without loss of generality, assume that there is a vertex
$w_3\in W$ such that $w_3u_3\in E(G)$. 

Since $|S|\geq 2$, there is a vertex $v'\in S$ such that $v'\neq v$. Moreover, since $G$ is connected, the vertex $v'$ has a neighbor $x$.
Since $v$ and $v'$ belong to the packing $S$, we have $v'x\in E(G)$, $vx\notin E(G)$, and $v'u\notin E(G)$ for every $u\in U$.

Suppose that $x$ is not adjacent to $u_1$. If $xw_1 \not\in E(G)$, then $G[\{v',x,w_1,u_1,v\}]$ is isomorphic to $P_3\cup P_2$, a contradiction. Thus, $xw_1 \in E(G)$. Therefore, since $N_G(w_1)\cap U =\{u_1\}$, we have that $xu_2 \in E(G)$; otherwise $G[\{v',x,w_1,v,u_2\}]\cong P_3\cup P_2$. Hence, $x$ is adjacent to at least one vertex in $\{u_1,u_2\}$. Without loss of generality, we assume that $N_G(u_1) = \{v,u_2,w_1,x\}$.

\noindent \textit{Case 1:} $u_3$ and $u_4$ are adjacent. Proposition~\ref{prop:U} guarantees that, for $i\in\{3,4\}$, there is a vertex $w_i\in W$ such that $N_G(w_i)\cap U=\{u_i\}$. Furthermore, by the symmetry between $u_1u_2$ and $u_3u_4$, the vertex $x$ has at least one neighbor in $\{u_3,u_4\}$. Without loss of generality, we assume that $N_G(u_4) = \{v,u_3,w_4,x\}$. See Figure~\ref{fig:Lemma12_1}

Thus, if $w_1w_4 \notin E(G)$, then $G[\{w_1,u_1,u_2,w_4,u_4\}] \cong P_3\cup P_2$, a contradiction. Therefore, $w_1w_4 \in E(G)$. Thus, since $N_G(\{u_1,u_4\}) \cap W = \{w_1,w_4\}$, the set $ D_1 = \{w_1\}$ dominates $(N_G(\{u_1,u_4\}) \cap W)$. Moreover, the set $D_2 = \{u_2,u_3\}$ dominates $(N_G(\{u_2,u_3\}) \cap W )\cup U \cup \{v\}$. Hence, $D = D_1\cup D_2$ dominates $X$ and $|D| = 3$, a contradiction. 
 
\begin{figure}[!h]
    \centering
    \begin{tikzpicture}
 \scalebox{0.75}{\node[draw, circle,inner sep=2pt, label=above:\scalebox{1.2}{$v$}, ] (A) at (0,2) {};

\node[draw, circle,inner sep=2pt, label=below right:\scalebox{1.2}{$u_1$}] (B) at (-2.25, 1) {};
\node[draw, circle,inner sep=2pt, label=below left:\scalebox{1.2}{$u_2$}] (C) at (-0.75, 1) {};
\node[draw, circle,inner sep=2pt, label=below right:\scalebox{1.2}{$u_3$}] (D) at (0.75, 1) {};
\node[draw, circle,inner sep=2pt, label=above:\scalebox{1.2}{$u_4$}] (E) at (2.25, 1) {};

\node[draw, circle,inner sep=2pt, label=below:\scalebox{1.2}{$w_1$}] (1) at (-2.25, -0.25) {};
\node[draw, circle,inner sep=2pt, label=below:\scalebox{1.2}{$w_2$}] (2) at (-0.75, -0.25) {};
\node[draw, circle,inner sep=2pt, label=below:\scalebox{1.2}{$w_3$}] (3) at (0.75, -0.25) {};
\node[draw, circle,inner sep=2pt, label=below:\scalebox{1.2}{$w_4$}] (4) at (2.25, -0.25) {};

\node[draw, circle,inner sep=2pt, label=above:\scalebox{1.2}{$v'$}] (V) at (-3, 2) {};
\node[draw, circle,inner sep=2pt, label=below:\scalebox{1.2}{$x$}] (X) at (-3, 1) {};

\draw[-] (V) -- (X);
\draw[-] (X) -- (B);
\draw[-] (A) -- (B);
\draw[-] (A) -- (D);
\draw[-] (A) -- (C);
\draw[-] (A) -- (E);
\draw[-] (D) -- (E);

\draw[-] (B) -- (1);
\draw[-] (C) -- (2);
\draw[-] (D) -- (3);
\draw[-] (B) -- (C);
\draw[-] (4) -- (E);
\draw[-] (X) to[out=15, in= 170] (E);
}
\end{tikzpicture}
\caption{Lemma~\ref{lem:rho2_P2cupP3_Unotindep}: Subgraph of $G$ for $u_3$ and $u_4$ adjacent. The remaining edges are analyzed in the proof.}
\label{fig:Lemma12_1}
\end{figure}
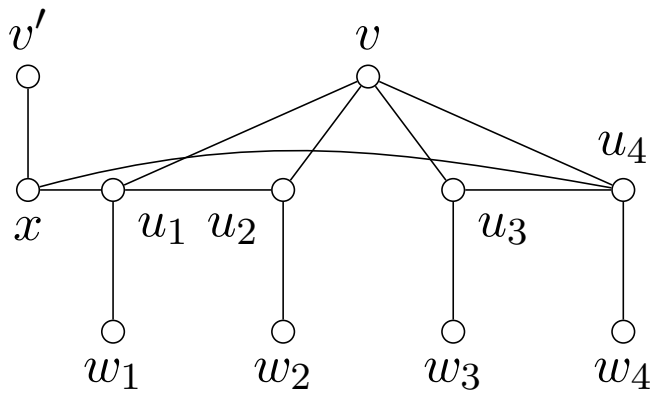

\noindent \textit{Case 2:}  $u_3$ and $u_4$ are not adjacent. Thus, without loss of generality, we assume that $u_3x \in E(G)$; since otherwise, $G[\{u_3,v,u_4,v',x\}]\cong P_3\cup P_2 $, a contradiction. 

Suppose that $x$ is adjacent to both $u_1$ and $u_2$. In that case, for $i \in \{1,2\}$ and $j \in (\{1,2\}\setminus\{i\}) $, we have that $N_G(u_i) = \{v,u_j, w_i,x\}$. Moreover, $N_G(x) = \{v',u_1,u_2,u_3\}$
 
Suppose that $u_4$ has a neighbor $y$ such that $y\neq v$. Note that $u_4$ is not adjacent to a vertex in $\{u_1,u_2,x\}$. Therefore, suppose that $y$ is not adjacent to any vertex in $\{u_1,u_2,x\}$. If $yv'\notin E(G)$, then $G[\{u_4,y,u_1,x,v'\}]\cong P_2\cup P_3$, a contradiction. On the other hand, if $yv'\in E(G)$, then $G[\{u_4,y,v',u_1,u_2\}]\cong P_3\cup P_2$, also a contradiction.
Thus, $y$ is adjacent to at least one vertex in $\{u_1,u_2,x\}$. 
Moreover, since $u_4$ is not adjacent to any vertex in $\{u_1,u_2,x\}$ and $y\neq v$, we have $y\in N_G(\{u_1,u_2,x\})\setminus\{u_1,u_2,x,v\}$, which implies that $y\in\{w_1,w_2,u_3,v'\}$. 
 
If $y=v'$, then $vu_4v'$ is a path in $G$, implying that $d_G(v,v')=2$, a contradiction since $v,v'\in S$. Furthermore, if $y=w_i$ for some $i\in\{1,2\}$, then $w_iu_4\in E(G)$, contradicting $N_G(w_i)\cap U=\{u_i\}$. Therefore, $y=u_3$, contradicting the assumption that $u_3$ and $u_4$ are not adjacent. Hence, $u_4$ has no neighbor distinct from $v$, and consequently $d_G(u_4)=1$.
 
However, since $d_G(u_4)=1$, for every $s\in S\setminus\{v\}$ we have $d_G(u_4,s)\geq4$. Therefore, the set $S'=(S\setminus\{v\})\cup\{u_4\}$ is a maximum packing with $|S'|=|S|$. Moreover, since $d_G(v)=4$ and $d_G(u_4)=1$, we have $|S'_1|>|S_1|$, contradicting the choice of $S$. Thus, $N_G(x) \cap \{u_1,u_2\} = \{u_1\}$.

 If $w_2x\notin E(G)$, then $G[\{v,u_2,w_2,v',x\}]\cong P_3\cup P_2$. Therefore, $w_2x\in E(G)$. Since $N_G(w_2)\cap U=\{u_2\}$ and $N_G(u_1)=\{v,u_2,w_1,x\}$, if there is an $i\in\{3,4\}$ such that $u_ix\notin E(G)$, then $G[\{w_2,x,v',u_i,v\}]\cong P_3\cup P_2$. In all these cases we have a contradiction. Therefore, both $u_3$ and $u_4$ are adjacent to $x$, implying that $\{v',u_1,u_3,u_4,w_2\}\subseteq N_G(x)$, a contradiction to $\Delta(G)=4$.
\end{proof}

\subsection*{$(2K_2\cup K_1)$-free graphs and $\rho \geq 2$}

\begin{lemma}\label{lem:rho2_2K2cupK1_Uindep}
Let $G$ be a connected $(2K_2\cup K_1)$-free graph with $\Delta(G)=4$,
and let $S$ be a maximum packing of $G$ with $v\in S$ and $|S|\geq2$.
If $U$ is an independent set, then there exists a set $D\subseteq V(G)$
that dominates $X=\{v\}\cup U\cup W$ and satisfies $|D|\leq3$.
\end{lemma}
\begin{proof}
If $d_G(v)\leq 3$, then $D=N_G(v)$ dominates $X$, since every vertex of $W$ has a neighbor in $U=N_G(v)$. 
Hence, $|D|\leq 3$. Therefore, assume that $d_G(v)=4$, and thus $U=N_G(v)=\{u_1,u_2,u_3,u_4\}$. Suppose, to the contrary, that there is no set $D\subset V(G)$ that dominates $X=\{v\}\cup U\cup W$ and satisfies $|D|\leq3$.
Since $|S|\geq2$, there is a vertex $v'\in S$ such that $v'\neq v$.

Suppose that for every pair of vertices $w,w'\in W$, there is a vertex $u\in U$ such that $w$ and $w'$ are both adjacent to $u$. By Proposition~\ref{prop:2D}, there is a set $D$ such that $|D|=2$, $D\subset U$, and $D$ dominates $W$. Therefore, the set $D'=D\cup\{v\}$ has cardinality $3$ and dominates $X$, a contradiction. Hence, there are at least two vertices in $W$ that do not share a neighbor in $U$. 

Therefore, without loss of generality, assume that $w_1,\ w_4 \in W$ and $(N_G(w_1) \cap N_G(w_4)) \cap U =\emptyset$. Furthermore, by the construction of $W$ there are vertices $u_1,\ u_4 \in U$  such that $u_1w_1 \in E(G)$ and $u_4w_4 \in E(G)$. 
Thus, if $w_1w_4\notin E(G)$, then $G[\{v',w_1,u_1,w_4,u_4\}]\cong 2K_2\cup K_1$, a contradiction. Therefore $w_1w_4 \in E(G)$.
 
Now, let $u$ be a vertex in $U\setminus\{u_1,u_4\}$. If $u$ is not adjacent to either $w_1$ or $w_4$, then $G[\{v',w_1,w_4,u,v\}]\cong 2K_2\cup K_1$, a contradiction. Hence, every vertex $u\in U\setminus\{u_1,u_4\}$ is adjacent to a vertex in $\{w_1,w_4\}$. Indeed, since $(N_G(w_1)\cap N_G(w_4))\cap U=\emptyset$ and $u_1,u_4\in N_G(w_1)\cup N_G(w_4)$,  every vertex $u\in U$ has exactly one neighbor in $\{w_1,w_4\}$. 

Let $w\in W$ be a vertex adjacent to neither $w_1$ nor $w_4$. We claim that $wu_1\in E(G)$. Suppose that $wu_1\notin E(G)$, and let $u\in N_G(w)\cap U$. If $uw_1\notin E(G)$, then $G[\{w,u,w_1,u_1,v'\}]\cong 2K_2\cup K_1$, a contradiction. Thus, $uw_1\in E(G)$ and, since every vertex of $U$ has exactly one neighbor in $\{w_1,w_4\}$, we have $uw_4\notin E(G)$. If $wu_4\notin E(G)$, then $G[\{w,u,w_4,u_4,v'\}]\cong 2K_2\cup K_1$, a contradiction. Hence, $wu_4\in E(G)$. However, $u_4w_1\notin E(G)$, and therefore $G[\{w,u_4,w_1,u_1,v'\}]\cong 2K_2\cup K_1$, a contradiction. Thus, $wu_1\in E(G)$.
Hence, the set $D=\{u_1,w_1,w_4\}$ dominates $X$ and $|D|=3$, a contradiction.
\end{proof}

\begin{lemma}\label{lem:rho2_2K2cupK1_Unotindep} 
Let $G$ be a connected $(2K_2 \cup K_1)$-free graph with $\Delta(G)=4 $. Among all maximum packings of $G$, let $S$ be one for which $|S_1|$ is
maximum, where $S_1=\{s\in S:d_G(s)=1\}$. Let $v\in S$ and suppose that $|S|\geq 2$.
If $U$ is not an independent set, then there exists a set $D \subseteq V(G)$ that dominates $X = \{v\} \cup U \cup W$ and satisfies $|D| \leq 3$.
\end{lemma}
\begin{proof}
If $d_G(v)\leq 3$, then $D=N_G(v)$ dominates $X$, since every vertex of $W$ has a neighbor in $U=N_G(v)$. Hence, $|D|\leq 3$. Therefore, assume that $d_G(v)=4$, and thus $U=N_G(v)=\{u_1,u_2,u_3,u_4\}$. Suppose, to the contrary, that there is no set $D\subseteq V(G)$ that dominates $X=\{v\}\cup U\cup W$ and satisfies $|D|\leq3$.
Since $|S|\geq2$, there exists a vertex $v'\in S\setminus\{v\}$.

Since $U$ is not an independent set, there is at least one pair of vertices $u,u'\in U$ such that $uu'\in E(G)$. 

\smallskip
\noindent \textit{Case 1:} There is only one pair of vertices $u,u'\in U$ such that $uu'\in E(G)$.

Suppose that there is a vertex $w\in W$ such that $w\notin N_G(\{u,u'\})$. By the construction of $W$, there is a vertex $u''\in U\setminus\{u,u'\}$ such that $u''w\in E(G)$. Therefore, $G[\{v',w,u'',u',u\}]\cong 2K_2\cup K_1$, a contradiction. Hence, $\{u,u'\}$ dominates $W$, implying that $\{u,u',v\}$ dominates $X$, a contradiction.

\smallskip  
\noindent \textit{Case 2:} There are at least two distinct pairs of vertices $u$ and $u'$ in $U$ such that $uu' \in E(G)$. 

Since $G[U]$ contains at least two edges, either two of them have a common endpoint or they are disjoint. In the first case, there is a vertex in $U$ with at least two neighbors in $U$. In the second case, suppose that the two edges are $u_1u_2$ and $u_3u_4$. If there is no edge joining $\{u_1,u_2\}$ and $\{u_3,u_4\}$, then $G[\{v',u_1,u_2,u_3,u_4\}]\cong 2K_2\cup K_1$, a contradiction. Hence, in either case, there is a vertex $u\in U$ such that $|N_G(u)\cap U|\geq2$.

By Proposition~\ref{prop:U}, there is a vertex $w\in W$ such that $N_G(w)\cap U=\{u\}$. Since $u$ is adjacent to $v$ and $\Delta(G)=4$, it follows that $|N_G(u)\cap U|=2$ and $|N_G(u)\cap W|=1$. Therefore, without loss of generality, assume that
$N_G(u_1)=\{v,u_2,u_3,w_1\}$.

Suppose that $N_G(u_4)\cap W\neq\emptyset$, and let $w\in N_G(u_4)\cap W$. Since $N_G(w_1)\cap U=\{u_1\}$ and $N_G(u_1)=\{v,u_2,u_3,w_1\}$, if $w_1w\notin E(G)$, then $G[\{v',u_1,w_1,u_4,w\}]\cong 2K_2\cup K_1$. Therefore, for every vertex $w\in N_G(u_4)\cap W$, we have $ww_1\in E(G)$. Consequently, if there is a vertex $w\in N_G(u_4)\cap W$ such that $wu_3\notin E(G)$, then $G[\{v',v,u_3,w_1,w\}]\cong 2K_2\cup K_1$. Therefore, $N_G(u_4)\cap W\subseteq N_G(u_3)$. Now, for any $w\in N_G(u_4)\cap W$, the set $\{u_2,u_3,w\}$ dominates $X$: it dominates $v$ and every vertex of $U$, while every vertex of $W$ adjacent to $u_1$ is $w_1$ and hence is adjacent to $w$, and every vertex of $W$ adjacent to $u_4$ is adjacent to $u_3$. In all these cases we have a contradiction. Hence, $u_4$ has no neighbors in $W$ and, consequently, by Proposition~\ref{prop:U}, $u_4$ has no neighbors in~$U$.

By Proposition~\ref{prop:U}, for each $i\in\{2,3\}$ there is a vertex $w_i\in W$ such that $N_G(w_i)\cap U=\{u_i\}$.
The configuration obtained so far is illustrated in Figure~\ref{fig:Lemma14_1}.

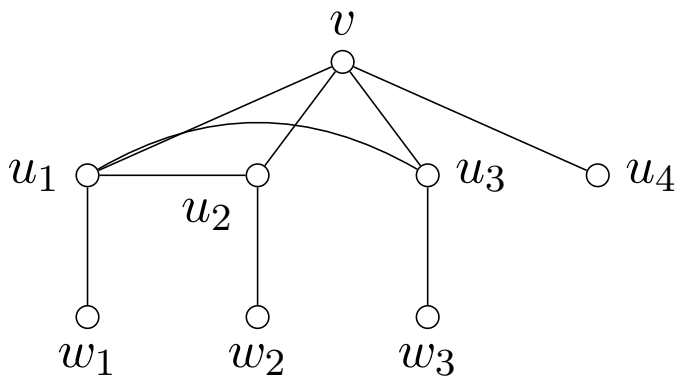
\begin{figure}[!h]
\centering

\begin{subfigure}[b]{0.46\textwidth}
\centering
\begin{tikzpicture}
\scalebox{0.75}{%
\node[draw, circle,inner sep=2pt, label=above:\scalebox{1.2}{$v$}] (A) at (0,2) {};

\node[draw, circle,inner sep=2pt, label=left:\scalebox{1.2}{$u_1$}] (B) at (-2.25, 1) {};
\node[draw, circle,inner sep=2pt, label=below left:\scalebox{1.2}{$u_2$}] (C) at (-0.75, 1) {};
\node[draw, circle,inner sep=2pt, label=right:\scalebox{1.2}{$u_3$}] (D) at (0.75, 1) {};
\node[draw, circle,inner sep=2pt, label=right:\scalebox{1.2}{$u_4$}] (E) at (2.25, 1) {};

\node[draw, circle,inner sep=2pt, label=below:\scalebox{1.2}{$w_1$}] (1) at (-2.25, -0.25) {};
\node[draw, circle,inner sep=2pt, label=below:\scalebox{1.2}{$w_2$}] (2) at (-0.75, -0.25) {};
\node[draw, circle,inner sep=2pt, label=below:\scalebox{1.2}{$w_3$}] (3) at (0.75, -0.25) {};

\draw[-] (A) -- (B);
\draw[-] (A) -- (D);
\draw[-] (A) -- (C);
\draw[-] (A) -- (E);

\draw[-] (B) -- (1);
\draw[-] (C) -- (2);
\draw[-] (D) -- (3);
\draw[-] (B) -- (C);
\draw[-] (B) to[bend left] (D);
}
\end{tikzpicture}
\caption{Subgraph with $|N_G(u_1)\cap U|=2$ and $|N_G(u_1)\cap W|=1$.}
\label{fig:Lemma14_1}
\end{subfigure}
\hfill
\begin{subfigure}[b]{0.46\textwidth}
\centering
\begin{tikzpicture}
\scalebox{0.75}{%
\node[draw, circle,inner sep=2pt, label=above:\scalebox{1.2}{$v$}] (A) at (0,2) {};

\node[draw, circle,inner sep=2pt, label=left:\scalebox{1.2}{$u_1$}] (B) at (-2.25, 1) {};
\node[draw, circle,inner sep=2pt, label=below left:\scalebox{1.2}{$u_2$}] (C) at (-0.75, 1) {};
\node[draw, circle,inner sep=2pt, label=right:\scalebox{1.2}{$u_3$}] (D) at (0.75, 1) {};
\node[draw, circle,inner sep=2pt, label=above:\scalebox{1.2}{$u_4$}] (E) at (2.25, 1) {};

\node[draw, circle,inner sep=2pt, label=below:\scalebox{1.2}{$w_1$}] (1) at (-2.25, -0.25) {};
\node[draw, circle,inner sep=2pt, label=below:\scalebox{1.2}{$w_2$}] (2) at (-0.75, -0.25) {};
\node[draw, circle,inner sep=2pt, label=below:\scalebox{1.2}{$w_3$}] (3) at (0.75, -0.25) {};

\node[draw, circle,inner sep=2pt, label=above:\scalebox{1.2}{$v'$}] (V) at (3, 2) {};
\node[draw, circle,inner sep=2pt, label=below:\scalebox{1.2}{$x$}] (X) at (3, 1) {};

\draw[-] (V) -- (X);
\draw[-] (X) -- (E);
\draw[-] (A) -- (B);
\draw[-] (A) -- (D);
\draw[-] (A) -- (C);
\draw[-] (A) -- (E);
\draw[-] (D) -- (C);

\draw[-] (B) -- (1);
\draw[-] (C) -- (2);
\draw[-] (D) -- (3);
\draw[-] (B) -- (C);
\draw[-] (B) to[bend left] (D);
}
\end{tikzpicture}
\caption{Subgraph of $G$ with $v'\in S$ and $xu_4\in E(G)$.}
\label{fig:Lemma14_2}
\end{subfigure}

\caption{Configurations used in the proof of Lemma~\ref{lem:rho2_2K2cupK1_Unotindep}. In Figure~\ref{fig:Lemma14_1}, the remaining edges are analyzed in the proof. Figure~\ref{fig:Lemma14_2} shows the configuration with $v'\in S$ and $xu_4\in E(G)$.}
\label{fig:Lemma14}
\end{figure}
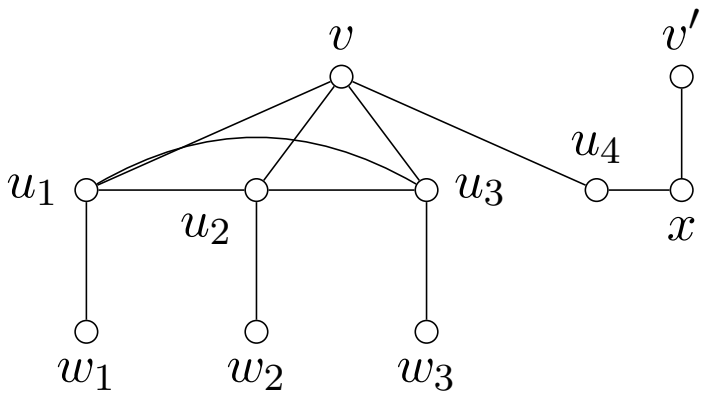

Suppose that $u_2$ and $u_3$ are not adjacent. If $w_2w_3\notin E(G)$, then $G[\{v'$, $u_2$, $w_2$, $u_3$, $w_3\}]\cong 2K_2\cup K_1$, a contradiction. Therefore, $w_2w_3\in E(G)$. This implies that $u_4$ is adjacent to at least one vertex in $\{w_2,w_3\}$; otherwise, $G[\{v',v,u_4,w_2,w_3\}]\cong 2K_2\cup K_1$, a contradiction. However, this contradicts the fact that $u_4$ has no neighbors in $W$. Hence, $u_2u_3\in E(G)$.

Moreover, if $d_G(u_4)=1$, then for every $s\in S\setminus\{v\}$ we have $d_G(u_4,s)\geq4$. Therefore, the set $S'=(S\setminus\{v\})\cup\{u_4\}$ is a maximum packing with $|S'|=|S|$. Since $d_G(v)=4$ and $d_G(u_4)=1$, we have $|S'_1|>|S_1|$, contradicting the choice of $S$. Hence, there is a vertex $x\neq v$ adjacent to $u_4$.

Since $u_4$ has no neighbors in $U\cup W$ and $xu_4\in E(G)$, we have $x\notin U\cup W$. Moreover, since $u_4\in U=N_G(v)$ and $x\notin U$, we have $d_G(v,x)=2$. Therefore, by the definition of $W$, we have $x\in N_G[S]$. Since $x\notin N_G[v]$, there is a vertex $v'\in S\setminus\{v\}$ such that $xv'\in E(G)$.
This configuration is illustrated in Figure~\ref{fig:Lemma14_2}.

For each $i\in\{1,2,3\}$, since $u_1,u_2,u_3$ induce a triangle and $N_G(w_i)\cap U=\{u_i\}$, we have $N_G(u_i)=\{v,u_j,u_k,w_i\}$, where $\{i,j,k\}=\{1,2,3\}$. In particular, $xu_i\notin E(G)$ for every $i\in\{1,2,3\}$.
Suppose that $xw_i\notin E(G)$ for some $i\in\{1,2,3\}$, and let $j\in\{1,2,3\}\setminus\{i\}$. Since $N_G(w_i)\cap U=\{u_i\}$, we have $u_jw_i\notin E(G)$. Therefore, $G[\{v,v',u_j,w_i,x\}]\cong 2K_2\cup K_1$, a contradiction. Hence, $xw_i\in E(G)$ for every $i\in\{1,2,3\}$. Thus, $N_G(x)\supseteq\{v',u_4,w_1,w_2,w_3\}$, contradicting $\Delta(G)=4$.
\end{proof}

Finally, we establish the main result of this section.

\begin{theorem}\label{thm:main-forbidden}
Let $G$ be a connected graph with $\Delta(G)=4$. If $G$ is either $(P_2\cup P_3)$-free or $(2K_2\cup K_1)$-free, then
$\gamma(G)\leq 3\rho(G).$
\end{theorem}
\begin{proof}
First, suppose that $\rho(G)=1$. By Lemma~\ref{lem:rho1}, we have that $\gamma(G)\leq 3 = 3\rho(G)$, and the result follows. 

Now, suppose that $\rho(G)\geq 2$. Among all maximum packings of $G$, let $S=\{v_1,v_2,\dots,v_{\rho(G)}\}$ be one for which $|S_1|$ is maximum, where $S_1=\{s\in S:d_G(s)=1\}$.
For every $i\in\{1,2,\dots,\rho(G)\}$, let $U_i=N_G(v_i)$, let $W_i$ be the set of vertices in $V(G)\setminus N_G[S]$ at distance $2$ from $v_i$, and let $X_i=W_i\cup N_G[v_i]$.

Suppose that there is a vertex $x\in V(G)$ such that $x\notin \bigcup_{i=1}^{\rho(G)}X_i$. 
By the construction of each $X_i$, the vertex $x$ has distance at least 3 from each vertex in $S$. 
Therefore, $S'=S \cup \{x\}$ is a packing in $G$ such that $|S'| >|S|$, contradicting the fact that $S$ is a maximum packing. 
Hence, $\bigcup_{i=1}^{\rho(G)}X_i=V(G)$.

If $G$ is $(P_2\cup P_3)$-free then, for each $i\in\{1,2,\dots,\rho(G)\}$, Lemmas~\ref{lem:rho2_P2cupP3_Uindep} and~\ref{lem:rho2_P2cupP3_Unotindep} imply, according to whether $U_i$ is independent or not, that there is a set $D_i$ that dominates $X_i$ and satisfies $|D_i|\leq3$. Similarly, if $G$ is $(2K_2\cup K_1)$-free, then Lemmas~\ref{lem:rho2_2K2cupK1_Uindep} and~\ref{lem:rho2_2K2cupK1_Unotindep} yield the same conclusion.

Let $D=\bigcup_{i=1}^{\rho(G)}D_i$. Since $D$ dominates every $X_i$, and $\bigcup_{i=1}^{\rho(G)}X_i=V(G)$, the set $D$ dominates $V(G)$. Moreover, $|D|=\left|\bigcup_{i=1}^{\rho(G)}D_i\right|\leq \sum_{i=1}^{\rho(G)} |D_i|\leq 3\rho(G)$. 
Therefore, $\gamma(G)\leq3\rho(G)$, completing the proof. 
\end{proof}

\section{Conclusion}\label{sec:concl}

In this paper, we study the relation between the domination number and the
packing number in three forbidden-subgraph classes. For connected $P_5$-free
graphs, we prove that
$$\gamma(G)\leq (\Delta(G)-1)\rho(G)$$
for every $\Delta(G)>2$, establishing a bound valid for arbitrary maximum
degree.

In particular, our result gives an affirmative answer to the Question~\ref{que:henning2026}
posed by Henning, Maniya, and Pradhan~\cite{henning2026} concerning the
Conjecture~\ref{conjec:D-1} of G\'omez and Guti\'errez, and strengthens the conjectured bound.
Moreover, if $G$ is a connected subcubic $P_5$-free graph, then we strengthen the result of
Henning, Maniya, and Pradhan~\cite{henning2026} by proving that
$\gamma(G)\leq 3$ for every such graph, with the stronger bound
$\gamma(G)\leq 2$ when $\rho(G)=1$.

For connected $(P_2\cup P_3)$-free and $(2K_2\cup K_1)$-free graphs with
maximum degree $4$, we prove that
$$\gamma(G)\leq 3\rho(G)=(\Delta(G)-1)\rho(G),$$
which also strengthens the bound proposed in Conjecture~\ref{conjec:D-1} for
these two classes.

\begin{figure}[!h]
    \centering
    \begin{tikzpicture}
 \scalebox{0.75}{\node[draw, circle,inner sep=2pt, label=above:\scalebox{1.2}{$v$}, ] (A) at (0,2) {};

\node[draw, circle,inner sep=2pt, label=left:\scalebox{1.2}{$u_1$}] (B) at (-2.25, 1) {};
\node[draw, circle,inner sep=2pt, label=left:\scalebox{1.2}{$u_2$}] (C) at (-0.75, 1) {};
\node[draw, circle,inner sep=2pt, label=right:\scalebox{1.2}{$u_3$}] (D) at (0.75, 1) {};
\node[draw, circle,inner sep=2pt, label=right:\scalebox{1.2}{$u_4$}] (E) at (2.25, 1) {};

\node[draw, circle,inner sep=2pt, label=below:\scalebox{1.2}{$w_1$}] (1) at (-0.75, -0.25) {};
\node[draw, circle,inner sep=2pt, label=below:\scalebox{1.2}{$w_2$}] (2) at (0.75, -0.25) {};
\node[draw, circle,inner sep=2pt, label=below:\scalebox{1.2}{$w_3$}] (3) at (2.25, -0.25) {};

\draw[-] (A) -- (B);
\draw[-] (A) -- (D);
\draw[-] (A) -- (C);
\draw[-] (A) -- (E);
\draw[-] (D) -- (C);

\draw[-] (B) -- (2);
\draw[-] (D) -- (3);
\draw[-] (B) -- (3);
\draw[-] (C) -- (3);
\draw[-] (E) -- (3);
\draw[-] (C) -- (1);
\draw[-] (D) -- (2);
\draw[-] (1) -- (2);
\draw[-] (1) -- (E);
}
\end{tikzpicture}
\caption{A connected graph $G$ with $\Delta(G)=4$ that is $P_5$-free, $(P_2\cup P_3)$-free, and $(2K_2\cup K_1)$-free, and satisfies $\rho(G)=1$ and $\gamma(G)=3$. Thus, $\gamma(G)=3\rho(G)$, showing that the bound is sharp for all three classes.}
\label{fig:sharp}
\end{figure}
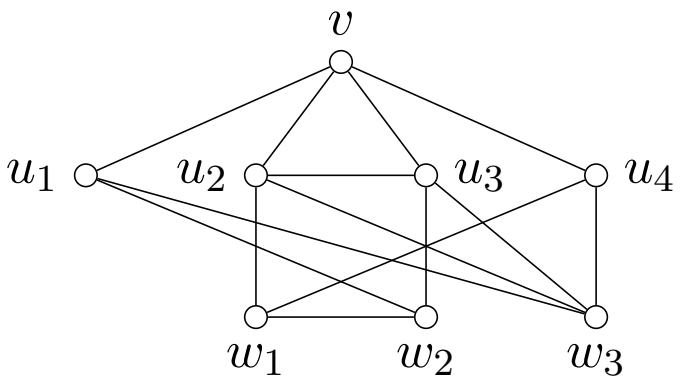

Finally, the bound $\gamma(G)\leq 3\rho(G)$ is sharp for each of the three
classes when $\Delta(G)=4$. Indeed, the graph in Figure~\ref{fig:sharp} is
simultaneously $P_5$-free, $(P_2\cup P_3)$-free, and
$(2K_2\cup K_1)$-free, has maximum degree $4$, and satisfies
$\rho(G)=1$ and $\gamma(G)=3$. Hence, $\gamma(G)=3\rho(G)$, showing, in
particular, that our general bound for connected $P_5$-free graphs is sharp
when $\Delta(G)=4$.

\section*{Acknowledgements}
This work was partially supported by 
Conselho Nacional de Desenvolvimento Científico e Tecnológico (CNPq) 317900/2025-0; 409288/2024-1; 
Coordena\c{c}\~ao de Aperfei\c{c}oamento de Pessoal de N\'ivel Superior - 
Brasil (CAPES) - Finance Code 001; 88887.374940/2026-00;
and  
FAPERJ-Fundação Carlos Chagas Filho de Amparo \`a Pesquisa do Estado do Rio de Janeiro Processo SEI-$260003/014835/2023$, E-$26/210.649/2023$.

\subsubsection*{Declaration of generative AI and AI-assisted technologies in the manuscript preparation process}
During the preparation of this manuscript, the authors used ChatGPT (OpenAI) to assist with writing, language revision, and consistency checks. The authors reviewed and edited the AI-assisted content and take full responsibility for the content of the manuscript.

\end{document}